\pdfoutput=1
\newcommand{\doctitle}{A Block-Coordinate Frank-Wolfe Splitting Algorithm}
\newcommand{\docmonth}{\today}
\newcommand{\docyear}{}
\newcommand{\docauthor}{Nicholas W. Harsell and Zev
Woodstock\footnote{Corresponding author:
\texttt{woodstzc@jmu.edu}}}
\newcommand{\docaffiliation}{Department of Mathematics \&
Statistics\\James Madison University\\
Harrisonburg, Virginia, USA}

\documentclass[a4paper]{article}

\usepackage[left=2cm, right=2cm, top=2cm, bottom=2cm]{geometry}
\usepackage{microtype}
\usepackage{enumitem}
\usepackage{etoolbox}

\usepackage{amsmath, amsthm, amscd, amsfonts, amssymb, graphicx,
color, xcolor, mathtools}
\usepackage{mathrsfs}
\usepackage{bm}
\usepackage{esint}
\usepackage{units}

\usepackage{algorithm}
\usepackage{algorithmic}

\usepackage{graphicx}
\usepackage{float}
\usepackage{subcaption}
\usepackage{booktabs}
\usepackage{xcolor}

\usepackage[bookmarksnumbered, colorlinks, plainpages,hyperindex]{hyperref}

\newtheorem{theorem}{Theorem}[section]
\newtheorem{assumption}{Assumption}
\newtheorem{lemma}[theorem]{Lemma}

\theoremstyle{definition}
\newtheorem{definition}[theorem]{Definition}

\theoremstyle{remark}
\newtheorem{remark}[theorem]{Remark}
\numberwithin{equation}{section}

\definecolor{labelkey}{rgb}{0,0.08,0.45}
\definecolor{refkey}{rgb}{0,0.6,0.0}
\definecolor{Brown}{rgb}{0.45,0.0,0.05}
\definecolor{dgreen}{rgb}{0.00,0.60,0.00}
\definecolor{dblue}{HTML}{0455BF}
\definecolor{orng}{HTML}{D35400}
\definecolor{dred}{HTML}{D90404}
\definecolor{Dblue}{HTML}{8602DC}
\definecolor{bluep}{HTML}{0171BD}
\definecolor{pblue}{rgb}{0.1176,0.5647,1}
\definecolor{pgreen}{rgb}{0.1961,0.8039,0.1961}
\definecolor{pred}{rgb}{1.0,0.2706,0.0}
\definecolor{pyellow}{rgb}{1.0,0.6471,0.0}

\hypersetup{linktocpage=true,citecolor=dblue,linkcolor=dgreen}

\definecolor{dred}{HTML}{D90404}
\definecolor{orng}{HTML}{D35400}

\newcommand{\Scal}[2]{\big\langle{#1}\;\big|\:{#2}\big\rangle}
\newcommand{\scal}[2]{{\langle{{#1}\mid{#2}}\rangle}}

\newcommand{\infconv}{\ensuremath{\mbox{\small$\,\square\,$}}}

\DeclareMathOperator{\dist}{dist}
\DeclareMathOperator{\argmin}{argmin}
\DeclareMathOperator{\lmo}{LMO}
\DeclareMathOperator{\proj}{Proj}
\DeclareMathOperator{\relint}{relint}
\DeclareMathOperator{\diam}{diam}

\newcommand{\NN}{\mathbb{N}}

\newcommand{\RR}{\mathbb{R}}

\newcommand{\HH}{\mathcal{H}}

\newcommand{\CCX}{\bigtimes_{i\in I}C_i}
\newcommand{\CCN}{\bigcap_{i\in I}C_i}

\newcommand{\HHH}{\boldsymbol{\mathcal{H}}}
\newcommand{\bx}{\boldsymbol{x}}
\newcommand{\by}{\boldsymbol{y}}
\newcommand{\bv}{\boldsymbol{v}}

\newcommand{\bigD}{\boldsymbol{\mathcal{D}}}
\newcommand{\DD}{\boldsymbol{\mathcal{D}}}
\newcommand{\distD}{\dist_{\boldsymbol{\mathcal{D}}}}

\newcommand{\Flt}{F_{\lambda_t}}
\newcommand{\Fltt}{F_{\lambda_{t+1}}}
\newcommand{\Fl}{F_\lambda}

\newcommand{\FltK}{F_{\lambda_{t+K}}}
\newcommand{\Flz}{F_{\lambda_0}}
\newcommand{\FlnK}{F_{\lambda_{nK}}}

\renewcommand\algorithmiccomment[1]{\hfill\#\ {#1}}

\DeclarePairedDelimiter{\floor}{\lfloor}{\rfloor}

\title{\doctitle}
\author{\docauthor\\ \docaffiliation}
\date{\docmonth\ \docyear}

\begin{document}

\maketitle

\begin{abstract}
    We provide a block-iterative version of the Split Conditional
    Gradient algorithm of Woodstock and Pokutta, newly allowing for
    only a subset of components to be activated via Linear
    Minimization Oracles (LMOs) at every iteration.
    This permits reducing the computational complexity of every
    iteration,
    and it allows for flexible block-iterative activation strategies
    that leverage a-priori knowledge about LMO runtimes. We prove that
    the distance to the feasible set and the Frank-Wolfe
gap of our problem subsequentially converges at an
$\mathcal{O}(\sqrt{\ln t} / t^{1/3})$ rate after $t$ iterations,
yielding stationarity guarantees in nonconvex settings.
\end{abstract}


%-------------------------------------------------------------
\section{Introduction}
\noindent
We consider the task of minimizing a function
$f:\HH \to \RR$, with an $L_f$-Lipschitz continuous gradient
subject to $m$ nonempty compact convex constraints ${(C_i)}_{i \in I}$,
where $I \coloneqq \{1, 2, \dots, m\}$. $\HH$ is a real Hilbert space
with inner product $\scal{\cdot}{\cdot}$ and induced norm $\|\cdot\|$.
The goal is to solve
\begin{equation}
\label{e:p}
    \underset{x \in \HH}{\text{minimize}} \ f(x) \quad \text{subject to} \quad x \in \CCN
\end{equation}
by using basic linear algebra
operations, access to evaluating $\nabla f$, and
evaluations of \emph{linear minimization oracles} (LMOs) for the
individual constraints, given by
\begin{equation}
(\forall i\in I)\quad\lmo_{C_i}\colon\HH\to C_i\colon x \mapsto
y\in\underset{v\in C_i}{\argmin}\,\scal{v}{x};
\end{equation}
see, e.g.,~\cite{FWjl} for a repository of common LMOs and~\cite{Comb21} for their complexities.
Although~\eqref{e:p} has been studied in great detail in the field
of splitting algorithms under the
assumption of access to projection operators onto the individual
sets, the present setting where we assume access to LMOs for the
individual sets is somewhat new; it appears that the first
convergence result allowing for nonconvex objective functions $f$
with Lipschitz continuous gradients
was published by Woodstock and Pokutta in 2025~\cite{scg}. The main
motivation for
studying Frank-Wolfe alternatives to projection-based splitting
algorithms is that the main Frank-Wolfe subroutines, LMOs,
are oftentimes computationally cheaper than projection,
particularly in high-dimensional settings~\cite{Comb21,Dunn78,Freu16,ol1}.

The main focus of this work is reducing the per-iteration
complexity of the Split Conditional Gradient algorithm,
Algorithm~\ref{alg:scg}~\cite{scg}, while maintaining stationarity
guarantees and convergence rates for solving~\eqref{e:p}. Motivated
by the success of block-iterative prox-based algorithms (see, e.g.,~\cite{Cegi15,Comb18,Otta88} and their references),
the goal is to provide a block-iterative analogue for the loop in
Lines~\ref{l:loop1}--\ref{l:loop2}. Although 
these $m$ updates can be performed in a parallel fashion, 
this poses an issue if $m$ processor cores are not
available. This issue also compounds in the common scenario when
the computational complexity of evaluating
LMOs significantly varies between constraints $C_i$ and $C_j$ for
$i\neq j$: such a scenario could cause several
processors to idle while waiting for the slowest LMO to finish
being evaluated.

Historically, these issues are also inherent to early proximal
splitting algorithms, and
our solution is inspired by the literature on proximal splitting
methods. Dating back to at least 1988, it has been possible in the
context of proximal splitting algorithms to only perform an update
on a \emph{block}, or subset, of the components $I_t\subset
\{1,\ldots,m\}$, leaving all other components unchanged; e.g.,
see~\cite{Otta88} and the many articles citing it. In particular,
for proximal splitting algorithms, one can show various forms of
convergence under the following mild assumption:
\begin{assumption}\label{a:big-k}
There exists $K \ge 1$ such that, for all iterations $t \in \NN$,
\begin{equation}
\bigcup_{k=0}^{K-1} I_{t+k} = I.
\end{equation}
\end{assumption}

Note that many common block-activation schemes, e.g., cyclic
activation, block-cyclic activation, and pseudorandom activation, 
arise as special cases of Assumption~\ref{a:big-k}; see,
e.g.,~\cite{bcg}. The present work appears to be the 
first usage of Assumption~\ref{a:big-k} to solve~\eqref{e:p}
with a Frank-Wolfe splitting approach.

One of the main obstacles in extending the results of
block-iterative proximal splitting algorithms to develop a
block-iterative Frank-Wolfe splitting algorithm is that the
underlying subroutines are very different. For instance, proximity
operators are always firmly nonexpansive, hence continuous, while
LMOs are often discontinuous. Hence, different proof strategies
must be devised.

Algorithm~\ref{alg:scg} comes from applying one Frank-Wolfe step to
a product space relaxation of~\eqref{e:p} that utilizes the
following construction relying on the classical product
space technique of~\cite{Pier84} and detailed in~\cite{scg}.

\begin{definition}[Product space reformulation, setup of~\cite{scg}]
\label{def:prodspace}
Let ${\{\omega_i\}}_{i=1}^m\subset(0,1]$ be convex weights satisfying $\sum_{i=1}^m \omega_i=1$.
Consider the product space $\HHH = \bigoplus_{i=1}^m \HH$, with
vectors denoted $\bx =(\bx^1,\bx^2,\dots,\bx^m) \in
\HHH$ where, for every $i\in\{1,\ldots,m\}$, $\bx^i\in\HH$, and for
ease of notation, $\bx^i$ is also identified with the zero-padded
vector in $\HHH$ with $i$th component $\bx^i$. For a subset $J
\subset \{1,\dots,m\}$, we write
$\bx^J = \sum_{j\in J}\bx^j \in \bigoplus_{j \in J}\HH$,
where $\bigoplus_{j \in J}\HH$ is identified with the coordinate
subspace of $\HHH$ consisting of vectors whose components are
zero outside of $J$.
The inner product on $\HHH$ is given by
$\scal{\bx}{\by}_{\HHH}=\sum_{i=1}^m \omega_i \scal{\bx^i}{\by^i}_{\HH}$,
and hence $\|\bx\|_{\HHH}^2=\sum_{i=1}^m \omega_i \|\bx^i\|_{\HH}^2$.
The \emph{diagonal subspace} is
$\bigD = \{ (\bx^1,\bx^2, \dots, \bx^m) \in \HHH \mid \bx^1 = \bx^2 =
\cdots = \bx^m \}$,
the \emph{averaging operator} is $A\colon\HHH\to\HH\colon
\bx\mapsto\sum_{i=1}^m \omega_i \bx^i$ and its adjoint is
denoted $A^*$.
Therefore, the projection onto $\DD$ is produced by repeating the
average $\sum_{i=1}^m \omega_i \bx^i$ in every component, i.e.,
$\proj_{\DD}=A^*A$. The \emph{distance} to $\bigD$ is then $\distD(\bx) \coloneqq \| \bx - \proj_{\bigD}\bx\|$.
For every $\bx\in\HHH$, $\bx$ solves
the \emph{product space reformulation}
\begin{equation}
\label{e:ps-ref}
\underset{\bx \in \DD \cap \big(\CCX\big)}{\text{minimize}} \ f(A\bx) \quad
\end{equation}
if and only if $A\bx$ solves~\eqref{e:p}. Algorithm~\ref{alg:scg}
comes from applying one Frank-Wolfe step to the following
\emph{product space relaxation},
where the hard constraint in $\DD$ is replaced by an
iteration-dependent soft penalty weighted by $\lambda_t\geq 0$:
\begin{equation}\label{e:relax}
\underset{\bx \in\CCX}{\text{minimize}} \
F_{\lambda_t}(\bx)\coloneqq f(A\bx)
+\frac{\lambda_t}{2}\dist_{\DD}^2(\bx).
\end{equation}

\end{definition}

Throughout this work, for $J \subset I$, elements of $\bigoplus_{j\in J}\HH$ will be viewed as their embeddings in $\HHH$, and all norms and inner products are taken with respect to $\HHH$ unless stated otherwise. Therefore, while no convex weights are explicitly written, by construction, they are incorporated implicitly through the inner product on $\HHH$. All gradients are computed with respect to the inner product on $\HHH$, as the inner product on $\HHH$ influences the corresponding gradient operator; see~\cite[Remark~2.55]{Livre1}.

\begin{algorithm}[htb]
    \caption{Split Conditional Gradient Algorithm}
    \begin{algorithmic}[1]\label{alg:scg}
        \REQUIRE Smooth function $f$, point $\bx_0 \in \CCX$, weights
$\{\omega_i\}_{i\in I}\subset\left]0,1\right]$  s.t. $\sum_{i \in
I}{\omega_i} = 1$
\STATE $x_0\leftarrow \sum_{i\in I}\omega_i\bx_0^i$
    
        \FOR{$t=0, 1$ \textbf{to} $\dotsc$}
            \STATE Choose penalty parameter $\lambda_t\in
            \left]0,+\infty\right[$
  \STATE Choose step size $\gamma_t\in
            \left]0,1\right]$

            \STATE $g_t \leftarrow \nabla
f(x_t)$  
        
        \FOR{$i=1$ \textbf{to} $m$}
\label{l:loop1}
                \STATE $\bv_{t}^i\leftarrow \textrm{LMO}_{C_i}(g_t + \lambda_t(\bx_t^i - x_t))$
                \STATE $\bx_{t+1}^i\leftarrow
                \bx_{t}^i+\gamma_t(\bv_{t}^i-\bx_{t}^i)$
        \ENDFOR
\label{l:loop2}

        \STATE $\bx_{t+1}\leftarrow \sum_{i\in I}\omega_i\bx_{t+1}^i$

    \ENDFOR

    \end{algorithmic}
\end{algorithm}

As noted in~\cite[Remark~2.4]{scg}, the choice of convex weights
allows prior knowledge regarding the relative importance of the
constraints to be incorporated into the model by assigning larger
weights to more important constraints. Furthermore, one can produce
a gradient on $\HHH$ by rescaling every $i$th component of a standard
Euclidean gradient (corresponding to inner product
$\scal{\bx}{\by}_{\mathcal{E}}=\sum_{i=1}^m\scal{\bx^i}{\by^i}_{\HH}$)
by $\omega_i^{-1}$.
Since Algorithm~\ref{alg:scg} relies on the
product space relaxation~\eqref{e:relax} with a Cartesian product
constraint,
our work builds on the results from~\cite{bcg}, which considers a
fixed objective function with a Cartesian product space constraint
(see also \cite{Beck15,Bomz24,Laco13,Osok16,Wang16} for related
results for Cartesian domains).
A main result of~\cite{bcg} shows
that, under Assumption~\ref{a:big-k}, one can show
$\mathcal{O}(K/\sqrt{t})$ convergence of the average Frank-Wolfe
gap on a nonconvex objective function.
 The challenge remains to account for
the fact that our sequence of penalty parameters
${\{\lambda_t\}}_{t\in\NN}$, and hence our objective functions,
\begin{equation}
\label{e:fl}
F_{\lambda}\colon\HHH\to\RR\colon\bx\mapsto
f(A\bx)+\frac{\lambda}{2}\dist_{\DD}^2(\bx)
\end{equation}
change between every iteration of Algorithm~\ref{alg:scg}; in fact,
$\lambda\to+\infty$ can be required in order to achieve
stationarity for~\eqref{e:p}~\cite[Example~2.13]{scg}.

Since $f$ is nonconvex, the usual stationarity criterion analyzed
for Frank-Wolfe algorithms is the \emph{Frank-Wolfe gap}, detailed in Section~\ref{sec:notation}.
It was recently shown in~\cite{frames} that Algorithm~\ref{alg:scg}
can also be analyzed using a sequence of Moreau envelopes
applied to the nonsmooth term, since $\iota_{\DD}\infconv
\frac{1}{2\lambda^{-1}}\|\cdot\|^2=\lambda\dist_{\DD}^2$. The work
goes on to demonstrate that, for open-loop stepsizes
$\gamma_t=\Theta(1/\sqrt{t})$ and smoothing schedules
$\lambda_t=\Theta(t^{1/4})$, one can show that the iterates of
Algorithm~\ref{alg:scg} exhibit a worst-case subsequential
convergence rate of 
$\mathcal{O}(1/t^{1/4})$ for both feasibility
$\dist_{\DD}(\bx_t)$ and the Frank-Wolfe gap
of~\eqref{e:p}~\cite{frames}.
In consequence, for the subsequence of iterates with
vanishing Frank-Wolfe gaps, every accumulation point $\bx_{\infty}$
yields a stationary point for~\eqref{e:p} via
$A\bx_{\infty}$~\cite{frames,scg}. While these results provide an
improvement to the underlying convergence analysis, \cite{frames}
nonetheless requires evaluating all $m$ LMOs at every iteration.

Our contributions are as follows. Firstly, we demonstrate that
subsequential convergence to a stationary point is guaranteed
with a Frank-Wolfe splitting approach, where only a subset of
LMOs are evaluated in parallel at every iteration. This
reduces the per-iteration complexity of a Frank-Wolfe splitting
algorithm from requiring $m$ LMOs to $|I_t|$ LMOs per iteration,
allowing for $1$ LMO per iteration if $I_t$ are singletons. 
As is standard with block-activated algorithms in other settings
\cite{bcg}, this impacts the convergence rate by a multiplicative
prefactor of $K$ satisfying Assumption~\ref{a:big-k}; when
all $m$ components are activated at every iteration,
Assumption~\ref{a:big-k} is satisfied with $K=1$, providing a
working short-step variant of Algorithm~\ref{alg:scg} with no
slowdown.
Finally, our analysis reveals an improved convergence rate: 
both feasibility
and the magnitude of the Frank-Wolfe gap of \eqref{e:p} are bounded
above by
$\mathcal{O}(K\sqrt{\ln t}/t^{1/3})$, which improves on the
state-of-the-art rate of $\mathcal{O}(1/t^{1/4})$~\cite{frames} in the
full-activation regime where $K=1$.
Up to logarithmic factors, our rate matches the existing best-known
$\mathcal{O}(1/t^{1/3})$ rate obtained by~\cite{Bohm21} on a
similar unconstrained problem of minimizing the sum of a smooth
function with a weakly-convex function by means of iterative
smoothing. An additional advantage of our block-iterative update
scheme is that cheaper blocks may be updated multiple times between
successive evaluations of more expensive $\lmo$s. This mirrors a
classical Newton-Shamanskii type update whereby the most expensive
computation is only refreshed once every $K$ iterations~\cite{Kell95,Sham67}.
Theorem~\ref{thm:conv-fw-gaps} shows that this flexibility can lead
to improved bounds on the Frank-Wolfe gap. 

\subsection{Preliminaries}
\label{sec:notation}

We say a function $ f\colon\HH\to\RR$ is $L_f$-\emph{smooth} if
$\nabla f$ is $L_f$-Lipschitz continuous, i.e.,
\begin{equation}
\label{e:smooth}
(\forall x,y\in\HH)\qquad \|\nabla f(x)-\nabla f(y)\|\leq
L_f\|x-y\|,
\end{equation}
which implies
\begin{equation}
\label{e:smooth2}
(\forall x,y \in \HH) \qquad f(y) - f(x) \le \scal{\nabla f(x)}{y -
x} + \frac{L_f}{2}\|x - y\|^2.
\end{equation}
Let $x\in\HH$ and let $C$ be a nonempty compact convex subset
of $\HH$. Then $x\in\HH$ is a stationary point of 
\begin{equation}
\label{e:generic}
\underset{x\in C}{\text{minimize}} \, f(x)
\end{equation}
if and only if $x\in C$ and its \emph{Frank-Wolfe gap},
\begin{equation}
\sup_{v\in C}\scal{\nabla f(x)}{x-v}=\scal{\nabla
f(x)}{x-\lmo_C(\nabla f(x))},
\end{equation}
is zero~\cite{CGsurvey}. For all $x \in C$, the Frank-Wolfe gap at $x$ is nonnegative. Thus, it is standard in Frank-Wolfe analysis
to show that the algorithm produces arbitrarily small Frank-Wolfe
gaps. Since our approach to solving~\eqref{e:p} also involves the
relaxed problem~\eqref{e:relax}, our analysis considers the
Frank-Wolfe gaps for both problems. Note that, by construction, the
Frank-Wolfe gap of the product space reformulation~\eqref{e:ps-ref}
at $\bx\in\HHH$ coincides with the Frank-Wolfe gap of the original
problem~\eqref{e:p} at $A\bx$~\cite{scg}:
\begin{equation}
\label{e:oggap}
\begin{aligned}
\underset{\bv\in\DD\cap\CCX}{\sup}\scal{A^*\nabla
f(A\bx)}{\bx-\bv}_{\HHH}
&=
\underset{\substack{v_1\in C_1,\ldots,v_m\in
C_m\\v_1=\cdots=v_m}}{\sup}\scal{\nabla f(A\bx)}{A\bx-A\bv}_{\HH}\\
&=
\underset{v\in\CCN}{\sup}\scal{\nabla f(A\bx)}{A\bx-v}_{\HH}.
\end{aligned}
\end{equation}
Although we ultimately seek to show that the iterates of our
algorithm are feasible and make~\eqref{e:oggap} vanish, as the
algorithm runs, we only have access to the Frank-Wolfe gap for
the smoothed relaxation~\eqref{e:relax}, outlined below.

\begin{definition}
\label{def:smooth-gap}
Let $\bx\in\HHH$ and let $\Fl$ be defined as in~\eqref{e:fl}.
For every $i\in I = \{1,\ldots,m\}$, the $i$th component of $\nabla
\Fl(\bx)$ is $\nabla^i \Fl(\bx) = \nabla f(A\bx) +
\lambda(\bx^i - A \bx)$.
Set $v_i = \lmo_{C_i}(\nabla^i \Fl(\bx))$ with the embedding $\bv^i \in \HHH$, so $\bv = \sum_{i \in I} \bv^i = \lmo_{\CCX}(\nabla \Fl(\bx))$. 
The \emph{smoothed Frank-Wolfe gap} is the Frank-Wolfe gap of the smoothed relaxation~\eqref{e:relax},
\begin{equation}
G_{I,\lambda}(\bx) = \scal{\nabla F_{\lambda}(\bx)}{\bx-\bv}_{\HHH}=\sum_{i\in I} \omega_i 
\scal{\nabla^i \Fl(\bx)}{\bx^i - \bv^i}_{\HH}.
\end{equation}
For every $i\in I$, the \emph{partial smoothed Frank-Wolfe gap} is
\[ G_{i, \lambda}(\bx) \coloneqq \scal{\nabla^i \Fl(\bx)}{\bx^i -
\bv^i}_{\HHH} = \omega_i \scal{\nabla^i \Fl(\bx)}{\bx^i-
\bv^i}_{\HH}, \]
and for every $J\subset I$, 
$G_{J, \lambda}(\bx) \coloneqq \sum_{i \in J} G_{i, \lambda}(\bx)$. We also note that $\Fl$ is $(L_f + \lambda)$-smooth.
\end{definition}

\begin{definition}
\label{d:huber}
Following~\cite{bcg},
to compactly account for both error regimes standard in
Frank-Wolfe analysis, we use the perspective
function of the Huber loss function:
    \[\rho:\RR \times \RR_{>0} : \rho(x,b) = \begin{cases}
        |x| - \frac b2 & \text{if } |x| \ge b \\
        \frac{|x|^2}{2b} & \text{if } |x| \le b.
    \end{cases}\]
Note that for $x \ge 0$ and $b > 0$, $\rho(0,b)=0$, $\rho(\cdot,b)$
is increasing, and $\rho(x,\cdot)$ is decreasing.
As a perspective function of a convex function, $\rho$ is
subadditive, i.e.,
    \begin{equation}
 \big(\forall x_i \ge 0, b_i > 0, i \in \{1,\dots,n\}\big) \qquad 
\sum_{i=1}^n \rho(x_i,b_i) \geq 
\rho \bigg(\sum_{i=1}^n x_i, \sum_{i=1}^n b_i \bigg),
\end{equation}
    and~\cite[Lemma~1.2]{bcg} shows that for all $x, c \ge 0$ and $b > 0$,
    $\frac{{(x-c)}^2}{2b}+c \ge \rho(x,b)$.
\end{definition}

\begin{algorithm}[htb]
    \caption{Split Block-Coordinate Frank-Wolfe}
    \begin{algorithmic}[1]
    \label{alg:sbcfw}
        \REQUIRE $L_f$-smooth function $f$, point $\bx_0 \in \CCX$,
        weights $\{\omega_i\}_{i\in I}\subset\left]0,1\right]$ s.t.
        $\sum_{i \in I}{\omega_i} = 1$, and access to
        ${(\textrm{LMO}_{C_i})}_{i \in I}$
where $I=\{1,\ldots,m\}$.
        \STATE~$x_0 \leftarrow \sum_{i=1}^m \omega_i \bx_0^i$
        \FOR{$t=0, 1$ \textbf{to} $\dotsc$}
            \STATE Choose a block $I_t \subset I, \ \textrm{s.t.} \ I_t \neq \varnothing$
            \STATE Choose parameter $\lambda_t\in
            \left]0,+\infty\right[$
            \STATE $g_t \leftarrow \nabla f(x_t)$
        \FOR{$i=1$ \textbf{to} $m$}
            \IF{$i\in I_t$}
                \STATE $\bv_{t}^i\leftarrow
\textrm{LMO}_{C_i}\big(g_t + \lambda_t(\bx_t^i - x_t)\big)$
                \STATE $\gamma_t^i \leftarrow \min\left\{1,
\frac{\scal{g_t + \lambda_t(\bx_t^i - x_t)}{\bx_t^i - \bv_t^i}}{(L_f +
\lambda_t)||\bx_t^i - \bv_t^i||^2}\right\}$
\algorithmiccomment{\text{F-W short-step: if
$\bx_t^i=\bv_t^i$, set $\gamma_t^i=0$}}
                \STATE $\bx_{t+1}^i\leftarrow
                \bx_{t}^i+\gamma_t^i(\bv_{t}^i-\bx_{t}^i)$
            \ELSE
                \STATE $\bx_{t+1}^i\leftarrow \bx_{t}^i$
            \ENDIF 
        \ENDFOR
        \STATE $x_{t+1} \leftarrow \sum_{i=1}^m \omega_i
\bx_{t+1}^i$
    \ENDFOR
    \end{algorithmic}
\end{algorithm}

The following Slater-type constraint qualification is sufficient to
guarantee existence of a bounded linear regularity constant that
will be used in our analysis \cite{Baus99}.

\begin{assumption}\label{a:relint}
    Let ${(C_i)}_{i \in I}$ denote a collection of nonempty compact
convex subsets of $\HH$. Assume
    \[ \bigcap_{i \in I} \relint C_i \ne \varnothing, \]
    where $\relint$ denotes the relative interior.
\end{assumption}

\section{Convergence}

Similarly to analysis of other block-iterative algorithms, one gains a prefactor involving $K$ in the
convergence rate \cite{bcg}, where $K$ is the constant coming from
Assumption~\ref{a:big-k}. As will be seen, one must accrue an
\emph{epoch} of iterations in order to guarantee a progress lemma
akin to prior Frank-Wolfe analyses like \cite{scg}.
\begin{definition}[Epoch]
\label{d:epoch}
    Let $K \ge 1$. For each $p \in \NN$, we call the set of
    subsequent iterations $\{pK, pK+1, \dots, (p+1)K-1\}$ the
    \emph{$p$th epoch}.
\end{definition}
\begin{remark}
\label{r:small-k}
Although we proceed with Assumption~\ref{a:big-k}, it is worth
noting that our proof techniques also yield convergence
under the following weaker assumption that allows for smaller
values of $K$:
\begin{equation}
\label{e:small-k}
(\forall p\in\NN)\qquad
\bigcup_{k=0}^{K-1} I_{pK+k} = I.
\end{equation}
In particular, instead of indexing for arbitrary iterations
$t\in\NN$, Lemmas~\ref{l:p_t} and \ref{l:eprog} would hold at every
$p$th epoch, $t=pK$, which also leads to the same convergence
result in Theorem~\ref{thm:conv-fw-gaps}, but for any $K$
satisfying \eqref{e:small-k}.
\end{remark}

\subsection{Epoch Progress}

It is expected that the increasing penalty 
$\lambda_t$ gives rise to additional error terms in the following
progress lemma.
To characterize per-epoch progress, Lemma~\ref{l:p_t} takes
inspiration from~\cite[Lemma~1.4]{bcg}, while accounting for the
fact that our subproblems have different objective functions.
In our analysis, the \emph{diameter} of a set $C\subset\HH$ is
$\diam(G) = \sup_{x,y \in C}\|x-y\|$.

\begin{lemma}[Progress through $P_t$]\label{l:p_t}
 Let $I=\{1,2,\dots,m\}$, and let
$\CCX \subset \HHH$ be a finite product of
nonempty compact convex subsets of $\HH$ with
$\diam\big(\CCX\big)=R$. Let
${\{I_t\}}_{t\in\NN}$ be a sequence of nonempty subsets of $I$, and suppose
that $K$ satisfies Assumption~\ref{a:big-k}. Let
${\{\lambda_t\}}_{t\in\NN}\subset\left]0,+\infty\right[$,  and for every $\lambda>0$, let
$F_\lambda$ be as
in~\eqref{e:fl}. Let ${\{\bx_t\}}_{t\in\NN} \subset \CCX$ be the sequence generated by
Algorithm~\ref{alg:sbcfw}. For every $J\subset I$, let
$G_{J,\lambda}$ be
as in Definition~\ref{def:smooth-gap} and for every $t\in\NN$ set
$\bv_t^J= \sum_{i \in J} \lmo_{C_i} \big(\nabla^i F_{\lambda_t}(\bx_t)\big)$
and
$L_t \coloneqq L_f + \lambda_t$, and for every $i\in I_t$, let
$ 
\gamma_t^i \coloneqq \min\{ 1,\, \frac{\scal{\nabla^i \Flt
(\bx_t)}{\bx_t^i - \bv_t^i}}
{L_{t}\|\bx_t^i-\bv_t^i\|^2} \}$  and
\[
    P_t \coloneqq \scal{\nabla
F_{\lambda_t}(\bx_t)}{\bx_t-\bx_{t+1}}-\frac{L_{t}\|\bx_t-\bx_{t+1}\|^2}{2}
+\frac{ \big\| \nabla^{I\setminus I_t}F_{\lambda_t}(\bx_t) -
\nabla^{I\setminus I_t}F_{\lambda_t}(\bx_{t+1})
\big\|^2}{2L_{t}}.
    \]
    Let $A$ and its adjoint $A^*$ be as in
Definition~\ref{def:prodspace}. Fix $t\in\NN$ and for every $k\in\{1,\dots,K-1\}$, define
 $J_k \coloneqq
\bigcup_{j=t+k}^{t+K-1} I_j$, and for every $i \in J_k \setminus
I_{t+k-1}$, let $\bv_{t+k}^{*i} \coloneqq
\lmo_{C_i}(\nabla^{i} F_{\lambda_{t+k-1}}(\bx_{t+k}))$. Define
    \[
    c_{t+k} \coloneqq \Scal{\bx_{t+k}^{J_k \setminus I_{t+k-1}} - {(A^*A\bx_{t+k})}^{J_k \setminus I_{t+k-1}}}{\bx_{t+k}^{J_k \setminus I_{t+k-1}} - \bv_{t+k}^*},
    \]
    and define $C_t \coloneqq \sum_{k=1}^{K-1}
(\lambda_{t+k}-\lambda_{t+k-1})c_{t+k}$ and
    $A_{t} \coloneqq \sum_{k=1}^{K-1} G_{I_{t+k-1}\cap J_k,\lambda_{t+k}} (\bx_{t+k}) \ge 0.
$
    Finally, let $\rho$ be given by Definition~\ref{d:huber}. Then:
    \begin{enumerate}
        \item
\label{l:P1} $(\forall J \subset I \setminus I_t) \quad P_t \ge
\rho\Big( \big| G_{I_t\cup J,\lambda_t}(\bx_t) - \scal{\nabla^J
F_{\lambda_t}(\bx_{t+1})}{\bx_t^J-\bv_t^J} \big|, \, L_{t} R^2
\Big)$.
        \item
\label{l:P2}
        $\sum_{k=0}^{K-1}P_{t+k} \ge \rho\Big(
{[G_{I,\lambda_t}(\bx_t) +A_{t} +C_t]}_+, \, \sum_{k=0}^{K-1}
L_{t+k}R^2 \Big)$, where ${[\cdot]}_+=\max\{0,\cdot\}$.
    \end{enumerate}
\end{lemma}
\begin{proof}
\ref{l:P1}: We include the following argument of
\cite[Lemma~1.4(i)]{bcg} for completeness. We begin by
considering $J=\varnothing$.
If $\bx_t^{I_t} = \bv_t^{I_t}$, we find $0 = P_t \ge
\rho(0,L_{t}R^2) = 0$, so \ref{l:P1} holds. Otherwise,
suppose $\bx_t^{I_t} \neq\bv_t^{I_t}$ and let $i\in I_t$. If
$\scal{\nabla^i \Flt(\bx_t)}{\bx_t^i - \bv_t^i} \ge
L_{t}\| \bx_t^i - \bv_t^i \|^2$, then $\gamma_t^i = 1$ and
$\bx_{t+1}^i = \bv_t^i$, yielding
    \begin{equation}\label{e:ptpt1}
        \scal{\nabla^i \Flt(\bx_t)}{\bx_t^i - \bx_{t+1}^i} -
\frac{L_{t}\| \bx_t^i - \bx_{t+1}^i \|^2}{2} = \rho \big(
\scal{\nabla^i \Flt(\bx_t)}{\bx_t^i - \bv_t^i}, L_{t}\|
\bx_t^i - \bv_t^i \|^2 \big).
    \end{equation}
    Similarly, if $\scal{\nabla^i \Flt(\bx_t)}{\bx_t^i - \bv_t^i}
\le L_{t}\|\bx_t^i - \bv_t^i \|^2$, then $\gamma_t^i =
\scal{\nabla^i \Flt(\bx_t)}{\bx_t^i - \bv_t^i} / (L_{t} \|
\bx_t^i - \bv_t^i \|^2)$, yielding
    $\scal{\nabla^i \Flt(\bx_t)}{\bx_t^i - \bx_{t+1}^i} = \scal{\nabla^i \Flt(\bx_t)}{\bx_t^i - \bv_t^i}^2/(L_{t}\|\bx_t^i - \bv_t^i\|^2) = L_{t}\|\bx_t^i - \bx_{t+1}^i\|^2$ and therefore
    \begin{align}
        \scal{\nabla^i \Flt(\bx_t)}{\bx_t^i - \bx_{t+1}^i} -
\frac{L_{t}\| \bx_t^i - \bx_{t+1}^i \|^2}{2} 
&=
\frac{\scal{\nabla^i \Flt(\bx_t)}{\bx_t^i -
\bv_t^i}^2}{2L_{t}\|\bx_t^i - \bv_t^i \|^2} \notag \\
        &= 
\rho \big( \scal{\nabla^i \Flt(\bx_t)}{\bx_t^i -
\bv_t^i}, L_{t} \| \bx_t^i - \bv_t^i \|^2 \big).
        \label{e:ptpt2}
    \end{align}
    In either case, shown by~\eqref{e:ptpt1} and~\eqref{e:ptpt2}, we always have
    \begin{equation}
        \scal{\nabla^i \Flt(\bx_t)}{\bx_t^i - \bx_{t+1}^i} -
\frac{L_{t}\| \bx_t^i - \bx_{t+1}^i \|^2}{2} = \rho \big(
\scal{\nabla^i \Flt(\bx_t)}{\bx_t^i - \bv_t^i},
        L_{t}\| \bx_t^i - \bv_t^i \|^2 \big).
    \label{e:p_t1}
    \end{equation}
Summing \eqref{e:p_t1} over $i \in I_t$ and using the fact that
$\bx^i_t = \bx^i_{t+1}$ for $i \in I \setminus I_t$, we have
    \begin{align}
       P_t\geq \scal{\nabla \Flt(\bx_t)}{\bx_t - \bx_{t+1}} - \frac{L_{t}\| \bx_t - \bx_{t+1} \|^2}{2} &= \scal{\nabla^{I_t} \Flt(\bx_t)}{\bx_t^{I_t} - \bx_{t+1}^{I_t}} - \frac{L_{t}\| \bx_t^{I_t} - \bx_{t+1}^{I_t} \|^2}{2} \notag \\
        &\geq \rho ( \scal{\nabla^{I_t} \Flt(\bx_t)}{\bx_t^{I_t} - \bv_t^{I_t}}, L_{t}\| \bx_t^{I_t} - \bv_t^{I_t} \|^2).
    \label{e:ipt1}
    \end{align}
    Thus, \ref{l:P1} holds for $J = \varnothing$. For arbitrary $J
\subset I \setminus I_t$, we follow the same arguments as
in~\cite[Lemma~1.4]{bcg}:
    \begin{align}\label{e:p_t-i}
        P_t &= \scal{\nabla \Flt(\bx_t)}{\bx_t-\bx_{t+1}} - \frac{L_{t}}{2} \|\bx_t-\bx_{t+1}\|^2
        + \frac{ \|\nabla^{I\setminus I_t}\Flt(\bx_t) - \nabla^{I\setminus I_t}\Flt(\bx_{t+1})\|^2 }{2L_{t}} \notag \\
        &\ge \scal{\nabla \Flt(\bx_t)}{\bx_t-\bx_{t+1}} - \frac{L_{t}}{2} \|\bx_t-\bx_{t+1}\|^2 + \frac{ \scal{\nabla^J\Flt(\bx_t) - \nabla^J\Flt(\bx_{t+1})}{\bx_t^J-\bv_t^J}^2 }{ 2L_{t}\|\bx_t^J-\bv_t^J\|^2 } \notag \\
        &\ge \rho\Big(
\scal{\nabla^{I_t}\Flt(\bx_t)}{\bx_t^{I_t}-\bv_t^{I_t}},
L_{t}\|\bx_t^{I_t}-\bv_t^{I_t}\|^2 \Big) \notag \\
        &\quad + \rho\Big( \big| \scal{\nabla^J\Flt(\bx_t) - \nabla^J\Flt(\bx_{t+1})}{\bx_t^J-\bv_t^J} \big|, L_{t}\|\bx_t^J-\bv_t^J\|^2 \Big) \notag \\
        &\ge \rho\Big( \big| G_{I_t\cup J,\lambda_t}(\bx_t) - \scal{\nabla^J\Flt(\bx_{t+1})}{\bx_t^J-\bv_t^J} \big|, L_{t} \|\bx_t^{I_t\cup J}-\bv_t^{I_t\cup J}\|^2 \Big) \notag \\
        &\ge \rho\Big( \big| G_{I_t\cup J,\lambda_t}(\bx_t) - \scal{\nabla^J\Flt(\bx_{t+1})}{\bx_t^J-\bv_t^J} \big|, L_{t} R^2 \Big),
    \end{align}
    which completes the proof of \ref{l:P1}. For \ref{l:P2}, we
rely on monotonicity and subadditivity of $\rho$ again when
summing~\eqref{e:p_t-i} over all indices $t+k$, where
$k\in\{0,\ldots,K-1\}$ with $J = J_k \setminus
I_{t+k}$ to find 
    \begin{align}\label{e:pt-sum}
        \sum_{k=0}^{K-1} P_{t+k} &\ge \rho \Bigg( \sum_{k=0}^{K-1}
\Big| G_{J_k,\lambda_{t+k}} (\bx_{t+k}) - \scal{\nabla^{J_k
\setminus I_{t+k}} F_{\lambda_{t+k}}(\bx_{t+k+1})}{\bx_{t+k}^{J_k
\setminus I_{t+k}} - \bv_{t+k}^{J_k \setminus I_{t+k}}} \Big|,
\sum_{k=0}^{K-1} L_{t+k}R^2 \Bigg) \notag \\
        &\ge \rho \Bigg( \Bigg| \sum_{k=0}^{K-1}
G_{J_k,\lambda_{t+k}} (\bx_{t+k}) - \scal{\nabla^{J_k \setminus
I_{t+k}} F_{\lambda_{t+k}}(\bx_{t+k+1})}{\bx_{t+k}^{J_k \setminus
I_{t+k}} - \bv_{t+k}^{J_k \setminus I_{t+k}}} \Bigg|,
\sum_{k=0}^{K-1}
L_{t+k}R^2 \Bigg).
    \end{align}
    Next, define
   \begin{equation} 
    \widetilde G_t \coloneqq \sum_{k=0}^{K-1} \Big(
G_{J_k,\lambda_{t+k}}(\bx_{t+k}) - \scal{\nabla^{J_k \setminus
I_{t+k}} F_{\lambda_{t+k}}(\bx_{t+k+1})}{\bx_{t+k}^{J_k \setminus
I_{t+k}} - \bv_{t+k}^{J_k \setminus I_{t+k}}} \Big).
\end{equation}
    For every $i\in J_k\setminus I_{t+k}$, set
$\widetilde\bv_{t+k}^i = \lmo_{C_i}
(\nabla^{i}F_{\lambda_{t+k}}(\bx_{t+k+1}))$ and note, for every
$\bv^i\in C_i$,\\
$\scal{\nabla^{i}F_{\lambda_{t+k}}(\bx_{t+k+1})}{\bv^i-\widetilde{\bv}_{t+k}^i}\geq
0$, so 
    \begin{align}\label{e:gt1}
        \begin{split}
            \widetilde G_t &= \sum_{k=0}^{K-1} \Big( G_{J_k,\lambda_{t+k}}(\bx_{t+k}) - \scal{\nabla^{J_k \setminus I_{t+k}}F_{\lambda_{t+k}}(\bx_{t+k+1})}{\bx^{J_k \setminus I_{t+k}}_{t+k+1} - \widetilde\bv_{t+k}} \\
            &\quad + \underbrace{\scal{\nabla^{J_k \setminus I_{t+k}}
F_{\lambda_{t+k}}(\bx_{t+k+1})}{\bv_{t+k}^{J_k \setminus I_{t+k}} -
\widetilde\bv_{t+k}} }_{\geq 0} \Big)
        \end{split}\notag \\
            &\geq \sum_{k=0}^{K-1} G_{J_k,\lambda_{t+k}}(\bx_{t+k}) - G_{J_k \setminus I_{t+k}, \lambda_{t+k}}(\bx_{t+k+1}).    
    \end{align}
Reindexing the sum in \eqref{e:gt1} and noting that $J_{K-1}=I_{t+K-1}$ (and therefore $J_{K-1}\setminus I_{t+K-1}=\varnothing$) yields
\begin{equation}
\label{e:gt2}
    \widetilde{G_t} \ge G_{J_0,\lambda_t}(\bx_t) + \sum_{k=1}^{K-1} \Big( G_{J_k,\lambda_{t+k}}(\bx_{t+k}) - G_{J_k\setminus I_{t+k-1},\lambda_{t+k-1}}(\bx_{t+k}) \Big).
\end{equation}
For every $k\in\{1,\ldots,K-1\}$, $J_k = (J_k\setminus I_{t+k-1}) \cup (J_k\cap I_{t+k-1})$, and therefore
\begin{equation}
    G_{J_k,\lambda_{t+k}}(\bx_{t+k}) = G_{J_k\setminus I_{t+k-1},\lambda_{t+k}}(\bx_{t+k}) + G_{I_{t+k-1}\cap J_k,\lambda_{t+k}}(\bx_{t+k}).
\end{equation}
Using the definition of $\bv_{t+k}^{*i}$, the sum in~\eqref{e:gt2} then continues to
\begin{align}
\label{e:gt3}
    &\sum_{k=1}^{K-1} \Big( G_{J_k,\lambda_{t+k}}(\bx_{t+k}) - G_{J_k\setminus I_{t+k-1},\lambda_{t+k-1}}(\bx_{t+k}) \Big) \notag\\
    =& \sum_{k=1}^{K-1} \Big( G_{I_{t+k-1}\cap J_k,\lambda_{t+k}}(\bx_{t+k}) + G_{J_k\setminus I_{t+k-1},\lambda_{t+k}}(\bx_{t+k}) - G_{J_k\setminus I_{t+k-1},\lambda_{t+k-1}}(\bx_{t+k}) \Big) \notag \\
    \ge& \sum_{k=1}^{K-1} \Big( G_{I_{t+k-1}\cap J_k,\lambda_{t+k}}(\bx_{t+k}) + (\lambda_{t+k} - \lambda_{t+k-1}) \scal{\bx^{J_k\setminus I_{t+k-1}}_{t+k} - {(A^*A \bx_{t+k})}^{J_k\setminus I_{t+k-1}}}{\bx^{J_k\setminus I_{t+k-1}}_{t+k} - \bv_{t+k}^*} \Big) \notag \\
    =& \sum_{k=1}^{K-1} G_{I_{t+k-1} \cap J_k, \lambda_{t+k}}(\bx_{t+k}) + \sum_{k=1}^{K-1} (\lambda_{t+k} - \lambda_{t+k-1}) c_{t+k}.
\end{align}
By Assumption~\ref{a:big-k}, $J_0 = I$. Finally,
simplifying~\eqref{e:gt2} using~\eqref{e:gt3}, the definition of
$A_{t}$, the definition of $C_t$, and nonnegativity of Frank-Wolfe gaps yields
\begin{equation}
\widetilde G_t  \geq G_{I, \lambda_t}(\bx_t) + A_{t} + C_t.
\end{equation}
    Using monotonicity of $\rho$ and \eqref{e:pt-sum}, we find the
final inequality chain:
    \begin{equation}
        \sum_{k=0}^{K-1} P_{t+k} \ge \rho \bigg( \widetilde G_t,
\sum_{k=0}^{K-1} L_{t+k}R^2 \bigg)
        \ge \rho \bigg( {\big[ G_{I, \lambda_t}(\bx_t) + A_{t} +
C_t \big]}_+, \sum_{k=0}^{K-1} L_{t+k} R^2 \bigg),
        \label{e:ptfinal}
    \end{equation}
    where ${[\cdot]}_+ \coloneqq \max\{\cdot, 0\}$.
\end{proof}

\begin{remark}[Interpretation of $A_t$ and $C_t$]
\label{r:At}
    In Lemma~\ref{l:p_t}, $A_t$ represents the additional progress
    obtained from blocks that are updated more than once during the
    $t$th epoch. Because it is a sum of partial smoothed Frank-Wolfe gaps
    evaluated over $\CCX$, $A_t$ is nonnegative, as mentioned in Section~\ref{sec:notation}. The term
    $C_t$, meanwhile, quantifies the error introduced by changing
    the penalty parameter $\lambda_t$ within an epoch.
\end{remark}

Next, we use Lemma~\ref{l:p_t} to characterize per-epoch progress.

\begin{lemma}[Per-Epoch Progress]
\label{l:eprog}
    Let $I=\{1,2,\dots,m\}$, and let $\CCX\subset\HHH$ be a finite
product of nonempty compact convex subsets of $\HH$ with
$\diam\big(\CCX\big)=R$. Let ${\{I_t\}}_{t\in\NN}$ be a sequence of
nonempty subsets of $I$, and suppose that $K$ satisfies
Assumption~\ref{a:big-k}. Let
${\{\lambda_t\}}_{t\in\NN}\subset\left]0,+\infty\right[$ be a
nondecreasing sequence, and, for every $\lambda>0$, let $\Fl$ and
$\distD$ be as in~\eqref{e:fl}. Let ${\{\bx_t\}}_{t\in\NN} \subset
\CCX$ be the sequence generated by Algorithm~\ref{alg:sbcfw}. For
every $J\subset I$, let $G_{J,\lambda}$ be as in
Definition~\ref{def:smooth-gap}. For every $t\in\NN$, define $C_t$
and $A_t$ as in
Lemma~\ref{l:p_t}, and let $\rho$ be given by
Definition~\ref{d:huber}. Then, for every $t\in\NN$,
    \begin{equation}
    \label{e:eprog}
        \begin{split}
            \Flt(\bx_t) - \FltK(\bx_{t+K}) \ge \frac12 \rho \Big( {\big[G_{I, \lambda_t}(\bx_t) + A_{t} + C_t\big]}_+, \sum_{k=0}^{K-1} (L_f + \lambda_{t+k}) R^2 \Big)
            \\ - \sum_{k=0}^{K-1} \frac{\lambda_{t+k+1}-\lambda_{t+k}}{2} \distD^2(\bx_{t+k+1}).
        \end{split}
    \end{equation}
\end{lemma}
\begin{proof}
    We first observe that
    \begin{equation}
    \label{e:d-flt}
        F_{\lambda_t}(\bx_t) - F_{\lambda_{t+1}}(\bx_{t+1}) = F_{\lambda_t}(\bx_t) - F_{\lambda_t}(\bx_{t+1}) - \frac{\lambda_{t+1}-\lambda_t}{2} \distD^2(\bx_{t+1}).
    \end{equation}
    Since $\Flt$ is $L_f + \lambda_t$-smooth,~\eqref{e:smooth2} gives us
    \begin{equation}
\label{e:42}
        \Flt(\bx_t) - \Flt(\bx_{t+1}) \ge \scal{\nabla \Flt(\bx_t)}{\bx_t - \bx_{t+1}} - \frac{L_f + \lambda_t}{2} \| \bx_t - \bx_{t+1} \|^2.
    \end{equation}
    Therefore,~\eqref{e:d-flt} provides
    \begin{equation}
    \label{e:sum1}
    \begin{split}
        \Flt(\bx_t) - \Fltt(\bx_{t+1}) \ge \scal{\nabla \Flt(\bx_t)}{\bx_t - \bx_{t+1}} - \frac{L_f + \lambda_t}{2} \| \bx_t - \bx_{t+1} \|^2  - \frac{\lambda_{t+1}-\lambda_t}{2} \distD^2(\bx_{t+1}).
    \end{split}
    \end{equation}
Using an analogous argument to \cite[Lemma~3.1]{bcg} and Lipschitz
continuity of the gradient,
    \begin{equation}
        \Flt(\bx_t) - \Flt(\bx_{t+1}) \geq
\frac{(L_f+\lambda_t)\|\bx_t-\bx_{t+1}\|^2}{2}
\geq
 \frac{\| \nabla
\Flt(\bx_t) - \nabla \Flt(\bx_{t+1}) \|^2}{2(L_f + \lambda_t)}.
    \end{equation}
    When this is applied to~\eqref{e:d-flt}, we get
    \begin{equation}
    \label{e:sum2}
        \Flt(\bx_t) - \Fltt(\bx_{t+1}) \ge \frac{\| \nabla \Flt(\bx_t) - \nabla \Flt(\bx_{t+1}) \|^2}{2(L_f + \lambda_t)} - \frac{\lambda_{t+1}-\lambda_t}{2} \distD^2(\bx_{t+1}).
    \end{equation}
    Summing~\eqref{e:sum1} and~\eqref{e:sum2}, we find
    \begin{equation}
        \begin{split}
            2\big(\Flt(\bx_t) - \Fltt(\bx_{t+1})\big) \ge \scal{\nabla \Flt(\bx_t)}{\bx_t - \bx_{t+1}} - \frac{L_f + \lambda_t}{2} \| \bx_t - \bx_{t+1} \|^2 \\
            +\frac{\| \nabla \Flt(\bx_t) - \nabla \Flt(\bx_{t+1}) \|^2}{2(L_f + \lambda_t)} - (\lambda_{t+1}-\lambda_t) \distD^2(\bx_{t+1}).
        \end{split}
    \end{equation}
    Then, by definition of the norm on $\HHH$,
    \begin{equation}
        \begin{split}
            2\big(\Flt(\bx_t) - \Fltt(\bx_{t+1})\big) \ge \scal{\nabla \Flt(\bx_t)}{\bx_t - \bx_{t+1}} - \frac{L_f + \lambda_{t}}{2} \| \bx_t - \bx_{t+1} \|^2 \\
            +\frac{\| \nabla^{I \setminus I_t} \Flt(\bx_t) -
\nabla^{I \setminus I_t} \Flt(\bx_{t+1}) \|^2}{2(L_f +
\lambda_{t})} - (\lambda_{t+1}-\lambda_t) \distD^2(\bx_{t+1}).
        \end{split}
    \label{e:bound1}
    \end{equation}
    Using the definition of $P_t$ from Lemma~\ref{l:p_t} on~\eqref{e:bound1}, we find
    \begin{equation}
    \label{e:bound2}
        2\big(\Flt(\bx_t) -\Fltt(\bx_{t+1})\big) \ge P_t -(\lambda_{t+1}-\lambda_t) \distD^2(\bx_{t+1}).
    \end{equation}
    Summing~\eqref{e:bound2} from $t$ to $t+K-1$, invoking
Lemma~\ref{l:p_t}\ref{l:P2}, and dividing by $2$, we find
\eqref{e:eprog}.
\end{proof}

\begin{remark}[Epoch-Based $\lambda$ Schedule]
\label{r:lambda}
    Holding $\lambda_t$ constant throughout an epoch (e.g.
    $\lambda_t={(\floor{t/K}+1)}^q$) brings $C_t = \sum_{k=1}^{K-1}(\lambda_{t+k}-\lambda_{t+k-1}) c_{t+k} = 0$ in the result of
    Lemma~\ref{l:p_t}; Lemma~\ref{l:p_t} then yields the
    same result as~\cite[Lemma~1.4]{bcg}. In this case, $C_t$ also
    drops out of the result of Lemma~\ref{l:eprog} and the $\max$
    operator ${[\cdot]}_+$ in~\eqref{e:ptfinal} and~\eqref{e:eprog} acts as the identity
    operator and need not be written. 
\end{remark}

\begin{lemma}
\label{l:tb1}
Let $I=\{1,\dots,m\}$, let $\CCX\subset\HHH$ be a finite product of
nonempty compact convex subsets of $\HH$, and suppose
Assumption~\ref{a:relint} holds. Let $\lambda > 0$, let
$\bx\in\CCX$, let $\Fl$, $\DD$, and $\distD$
be defined as in
Definition~\ref{def:prodspace}, and let $G_{I, \lambda}$ be as in
Definition~\ref{def:smooth-gap}.
Then, there exists $\kappa>0$ such that
\begin{equation}
\label{e:h1}
\dist_{\bigD \cap \CCX} (\bx) \leq \kappa \distD(\bx).
\end{equation}
Therefore,
\[\distD^2(\bx) \leq
2\frac{L_f^2\kappa^2}{\lambda^2}+2
\frac{G_{I,\lambda}(\bx)}{\lambda}.\]
\end{lemma}
\begin{proof}
Using~\cite[Corollary~6]{Baus99} and Assumption~\ref{a:relint},
\eqref{e:h1} holds. It
follows from~\cite[Lemma~6.4]{frames} and subadditivity of the
square root that 
$
\distD(\bx) \leq \frac{L_f\kappa}{2
\lambda}+\frac{1}{2}(\frac{L_f^2\kappa^2}{\lambda^2}+\frac{4
G_{I,\lambda}(\bx)}{\lambda})^{1/2}\leq \frac{L_f\kappa}{\lambda} +
(\frac{G_{I,\lambda}(\bx)}{\lambda})^{1/2},
$
so an AM-QM inequality provides $\distD^2(\bx) \leq
2\frac{L_f^2\kappa^2}{\lambda^2}+2
\frac{G_{I,\lambda}(\bx)}{\lambda}$.
\end{proof}

\begin{lemma}
\label{l:tb2log}
Let ${\{y_t\}}_{t \in \NN}$ and ${\{r_t\}}_{t \in \NN}$ be nonnegative sequences of real numbers, let
$\nu<0$, let $C>0$, set $Y_t=\max_{0\le k\le t}y_k$, suppose that
$r_t\to 0$, and for every $t\ge1$,
    \begin{equation}
    \label{e:abstract-bound-log}
        y_t\le r_t + Ct^\nu(\ln(t)+1)Y_t.
    \end{equation}
    Then, for every $t\ge1$,
    $Y_t\le \max\bigl\{ Y_{T-1}, 2\max_{k\ge0}r_k \bigr\} \eqqcolon M<+\infty$,
    where $T\ge2$ is any integer satisfying $Ct^\nu(\ln(t)+1)\le \frac12$ for all $t\ge T$. Consequently,
    \begin{equation}
\label{e:l1}
 y_t\le r_t + CM t^\nu(\ln(t)+1). 
\end{equation}
\end{lemma}
\begin{proof}
    Since $r_t\to0$, $R=\max_{k\ge0}r_k$ is finite. 
Since $t^\nu(\ln(t)+1)\to0$, there exists
$T\ge2$ such that
    $Ct^\nu(\ln(t)+1)\le \frac12$ for all $t\ge T$. We shall show
that $Y_t\le \max\{Y_{T-1},2R\}$. For every $t\le T-1$, this is
immediate from the definition of $Y_{T-1}$. Now suppose for
induction that $t\ge T$
and $Y_{t-1}\le M$, where $M=\max\{Y_{T-1},2R\}$. If $y_t\le
Y_{t-1}$, then $Y_t=Y_{t-1}\le M$. Otherwise $y_t>Y_{t-1}$, so
$Y_t=y_t$ and $Y_t \le R + Ct^\nu(\ln(t)+1)Y_t \le R+\frac12Y_t$.
Hence $\frac12Y_t\le R$, which implies $Y_t\le 2R\le M$. Therefore
$Y_t\le M$ for every $t\ge1$, and substituting this bound
into~\eqref{e:abstract-bound-log} yields~\eqref{e:l1}.
\end{proof}

\begin{lemma}
\label{l:bp-sum}
Let $I=\{1,\dots,m\}$ and suppose Assumption~\ref{a:relint} holds. Let ${\{\bx_p\}}_{p \in \NN} \subset \CCX$. Choose
$\lambda_0 \in \RR_{>0}$ and for $p \in \NN$, let $\lambda_p \coloneqq
\lambda_0{(p+1)}^q$ with $q \in \left]0,1\right[$. Let $\distD$ be
defined as in Definition~\ref{def:prodspace} and let $\Fl$ be
defined as in Definition~\ref{def:prodspace}. For each $\lambda_p$,
let $G_{I, \lambda_p}$ be as in Definition~\ref{def:smooth-gap} and
define
    \[
    b_p \coloneqq \frac{\lambda_{p+1}-\lambda_p}{2}\distD^2(\bx_{p+1}).
    \]
    For all $n \ge 1$, define
    \[
    \overline{G}_n \coloneqq \max_{1\leq k\leq n} \frac1k \sum_{p=0}^{k-1} G_{I,\lambda_p}(\bx_p).
    \]
    Then there exists $\kappa>0$ such that, for every $n\geq 2$,
    \begin{equation}
    \label{e:bp-sum}
        \sum_{p=0}^{n-1} b_p \leq \frac{L_f^2 \kappa^2}{\lambda_0} + q\overline{G}_n (\ln(n)+1).
    \end{equation}
\end{lemma}
\begin{proof}
    Applying Lemma~\ref{l:tb1} gives
    \begin{equation}
        \distD^2(\bx_{p+1}) \leq 2\frac{L_f^2\kappa^2}{\lambda_{p+1}^2} + 2\frac{G_{I,\lambda_{p+1}}(\bx_{p+1})}{\lambda_{p+1}}.
    \label{e:distbound}
    \end{equation}
    Consequently,~\eqref{e:distbound} applied to the definition of $b_p$ yields
    \begin{align}
        \sum_{p=0}^{n-1} b_p &\leq L_f^2\kappa^2 \sum_{p=0}^{n-1} \frac{\lambda_{p+1}-\lambda_p}{\lambda_{p+1}^2} + \sum_{p=0}^{n-1} \frac{\lambda_{p+1}-\lambda_p}{\lambda_{p+1}} G_{I,\lambda_{p+1}}(\bx_{p+1}).
    \label{eq:lem26.1}
    \end{align}
    Since $\lambda_p = \lambda_0{(p+1)}^q$, we find
    \begin{equation}
\label{e:bbound1}
        \sum_{p=0}^{n-1} \frac{\lambda_{p+1} - \lambda_p}{\lambda_{p+1}^2} < \sum_{p=0}^{n-1} \int_{\lambda_p}^{\lambda_{p+1}} \frac{1}{x^2} dx = \int_{\lambda_0}^{\lambda_n} \frac{1}{x^2} dx
=
\frac{1}{\lambda_0} -
\frac{1}{\lambda_n} < \frac{1}{\lambda_0}.
    \end{equation}
    To rewrite the second term of~\eqref{eq:lem26.1}, we
first use the fact that
 $1 - e^{-x} \le x$ for all $x \in \RR$,
to note 
    \begin{equation}
\frac{\lambda_{p+1}-\lambda_p}{\lambda_{p+1}} = 1 - {\Big(
\frac{p+1}{p+2} \Big)}^q
=1-
e^{\Big( -q \ln \frac{p+2}{p+1} \Big)}
\leq q\ln\Big(1+\frac{1}{p+1}\Big)
\leq \frac{q}{p+1}.
        \label{e:dp-over-p}
    \end{equation}
    From this, we find the second sum of~\eqref{eq:lem26.1} is bounded above by
    \begin{equation}
    \label{eq:lem26.2}
        \sum_{p=0}^{n-1} \frac q{p+1} G_{I,\lambda_{p+1}}(\bx_{p+1}) = \sum_{p=1}^n \frac qp G_{I,\lambda_p}(\bx_p).
    \end{equation}
    Next, we expand the righthand side of~\eqref{eq:lem26.2}. Let
   $ 
    S_p \coloneqq \sum_{j=1}^p G_{I,\lambda_j}(\bx_j)$ and $S_0
\coloneqq 0$.
    We then have
    \[
    \frac{S_p}{p} = \frac1p \sum_{j=1}^p G_{I,\lambda_j}(\bx_j) \leq \overline{G}_p
    \]
    and $\sum_{p=1}^n \frac1p G_{I,\lambda_p}(\bx_p)$ is equal to
   \begin{equation}
                \sum_{p=1}^n \frac1p (S_p-S_{p-1}) 
        = \sum_{p=1}^n \frac1p S_p - \sum_{p=2}^n \frac1p S_{p-1} 
        = \sum_{p=1}^n \frac1p S_p - \sum_{p=1}^{n-1} \frac1{p+1}
S_p 
        = \frac{S_n}{n} + \sum_{p=1}^{n-1} p\bigg(\frac1p-\frac1{p+1}\bigg)\frac{S_p}{p},
    \end{equation}
so
\begin{equation}
\sum_{p=1}^n \frac1p G_{I,\lambda_p}(\bx_p)
        \leq \overline{G}_n + \overline{G}_{n-1}
\sum_{p=1}^{n-1}\bigg(1-\frac{p}{p+1}\bigg) 
        \leq \overline{G}_n \sum_{p=1}^{n}\frac1p 
        \leq \overline{G}_n (\ln(n)+1).
    \label{e:bbound2}
\end{equation}
   Combining~\eqref{e:bbound1}, \eqref{e:bbound2},
and \eqref{eq:lem26.1} yields \eqref{e:bp-sum}.
\end{proof}
With this result, we are ready to begin analyzing the convergence of Frank-Wolfe gaps.
We consider the case mentioned in Remark~\ref{r:lambda} where
$\lambda_t$ is held constant over an epoch. In view of
Remark~\ref{r:small-k}, this theorem technically only requires 
accumulation of all components in $I$ at each integer multiple of
$K$.

\begin{theorem}[Convergence of Average Smoothed Frank-Wolfe Gaps]
\label{thm:conv-fw-gaps}
    Let $I=\{1,2,\dots,m\}$ and let
    $\CCX \subset \HHH$ be a finite product of
    nonempty compact convex sets with $\diam\big(\CCX\big)=R$, and suppose Assumption~\ref{a:relint} holds. Let
    ${\{I_t\}}_{t\in\NN}$ be a sequence of nonempty subsets of $I$, and suppose
    that $K$ satisfies Assumption~\ref{a:big-k}. Let
${\{\bx_t\}}_{t \in \NN} \subset \CCX$
    be the iterates of Algorithm~\ref{alg:sbcfw}. Choose $\lambda_0
    \in \RR_{>0}$ and for each iteration
    $t \in \NN$, define $\lambda_t \coloneqq \lambda_0{(\floor{t/K}+1)}^q$
    with $q \in \left]0,\frac12\right[$. Let $\distD$ and $\Fl$ be defined as in
    Definition~\ref{def:prodspace}. For each $\lambda_t$ and
    $J \subset I$, let $G_{J, \lambda_t}$ be as in
    Definition~\ref{def:smooth-gap}. For every $t\in\NN$, 
    define
    \[
    A_{t} \coloneqq \sum_{k=1}^{K-1} G_{I_{t+k-1} \cap (I_{t+k} \cup \dots \cup I_{t+K-1}),\lambda_{t+k}} (\bx_{t+k}) \ge 0,
    \]
    and define $H_0 \coloneqq \Flz(\bx_0) - \min \Flz(\CCX)$.
    Then, there exist numbers $M < +\infty$ and $\kappa > 0$ such that
    for all $n \ge 1$, the average epoch Frank-Wolfe gap 
    $\frac1n \sum_{p=0}^{n-1}G_{I,\lambda_{pK}}(\bx_{pK})$ is
    bounded above by
  \begin{equation}\label{e:bound-3}
        \begin{cases}
            \displaystyle \frac{ 2H_0 +
\frac{2L_f^2\kappa^2}{\lambda_0} + 2qM (\ln(n)+1) -\sum_{p=0}^{n-1}A_{pK} }{n} + \frac{K(L_f+\lambda_0 n^q)R^2}{2} & \displaystyle \text{if } n\le \frac{ 4(H_0+ \frac{L_f^2\kappa^2}{\lambda_0} + qM (\ln(n)+1)) }{ K(L_f+\lambda_0 n^q)R^2 },\\[1.5em]
            
            \displaystyle \frac{ \big( KR^2(L_f + \lambda_0) + 1
\big) \sqrt{H_0 + \frac{L_f^2\kappa^2}{\lambda_0} +
qM(\ln(n)+1)}}{n^{\frac{1-q}{2}}} -
\frac{\sum_{p=0}^{n-1}A_{pK}}{n} & \text{otherwise.}
        \end{cases}
    \end{equation}
%    \begin{equation}\label{e:bound-2}
%        \begin{cases}
%            \displaystyle \frac{ 2H_0 + \frac{L_f^2\kappa^2}{\lambda_0} + qM (\ln(n)+1) -\sum_{p=0}^{n-1}A_{pK} }{n} + \frac{K(L_f+\lambda_0 n^q)R^2}{2} & \displaystyle \text{if } n\le \frac{ 2(2H_0+ \frac{L_f^2\kappa^2}{\lambda_0} + qM (\ln(n)+1)) }{ K(L_f+\lambda_0 n^q)R^2 },\\[1.5em]
%            
%            \displaystyle \frac{ \big( KR^2(L_f + \lambda_0) + 1 \big) \sqrt{H_0 + \frac{L_f^2\kappa^2}{2\lambda_0} + \frac{qM}{2}(\ln(n)+1)}}{n^{\frac{1-q}{2}}} - \frac{\sum_{p=0}^{n-1}A_{pK}}{n} & \text{otherwise.}
%        \end{cases}
%    \end{equation}
    In consequence, there exists a subsequence ${\{\bx_{p_nK}\}}_{n \in \NN}$ which has
    \begin{equation}
    \label{e:big-o}
        \max\Big\{\dist_{\DD}(\bx_{p_nK}),
\big|\max_{v\in\CCN}\scal{\nabla f(A\bx_{p_nK})}{A\bx_{p_nK} - v}\big| \Big\} \leq
        \mathcal O \bigg( \max \Big\{ \frac{1}{n^q}, \frac{\sqrt{\ln(n)}}{n^{(1-q)/2}} \Big\} \bigg),
    \end{equation}
    and with $q = \frac13$, both $\dist_{\DD}(\bx_{p_nK})$ and the
Frank-Wolfe gaps of~\eqref{e:p}
at $\{A\bx_{p_nK}\}_{n\in\NN}$ converge to zero at a rate of
$\mathcal O(\sqrt{\ln n}/n^{1/3})$. Furthermore, every accumulation
point $\bx^*$ of $\{\bx_{p_nK}\}_{n\in\NN}$ yields a stationary point
for
\eqref{e:p} via $A\bx^*$.
\end{theorem}
\begin{proof}
    Let $n \ge 1$. By definition, $\lambda_{t} = \lambda_{t+1} =
\cdots = \lambda_{(t+1)K-1}$. For each epoch $p$, we now denote
$\lambda_{pK} = \lambda_0{(p+1)}^q$ as the common value of
$\lambda_t$ for iterations $\{pK, pK+1, \dots, (p+1)K-1 \}$.
Additionally, using the definition of $\lambda_{pK}$, we find that
\[
    b_{pK} = \sum_{k=0}^{K-1} \frac{\lambda_{pK+k+1}-\lambda_{pK+k}}{2} \distD^2(\bx_{pK+k+1})
= \frac{\lambda_0 \big({(p+2)}^q - {(p+1)}^q\big)}{2}
\distD^2(\bx_{(p+1)K}).\]
It follows from \cite[Lemma~2.10]{scg} that $\Flz(\bx_0) -
\FlnK(\bx_{nK}) \le H_0$. Therefore, by Lemma~\ref{l:eprog},
summing \eqref{e:eprog} from $p=0$ to $n-1$, the left-hand side
telescopes; multiplying through
by $2$ and defining $B_n \coloneqq \sum_{p=0}^{n-1}b_{pK}$, we find
via subadditivity of $\rho$ that
    \begin{align}
    \label{e:231}
        2H_0 + 2B_n &\ge \rho \bigg( \sum_{p=0}^{n-1} G_{I,
\lambda_{pK}}(\bx_{pK}) + A_{pK}, \sum_{p=0}^{n-1} K(L_f +
\lambda_{pK}) R^2 \bigg).
    \end{align}
    Since $\rho(x,\cdot)$ is nonincreasing in its second argument and $\sum_{p=0}^{n-1} K(L_f+\lambda_{pK})R^2 \le nK(L_f + \lambda_{(n-1)K})R^2 =: W$, we may enlarge the second argument to $W$. Writing
    \[x \coloneqq \sum_{p=0}^{n-1} \big[G_{I,
\lambda_{pK}}(\bx_{pK}) + A_{pK}\big] \ge 0 \qquad \text{and} \qquad \xi \coloneqq
2H_0 + 2B_n \ge 0,\]
    we obtain $\xi \ge \rho(x, W)$. By Definition~\ref{d:huber} and strict monotonicity of $\rho$ in $x$ (for $x \ge 0$):
    \begin{itemize}
        \item if $\xi \ge \frac{W}{2}$, then $\xi \ge \rho(x,W) \iff x \le \xi + \frac{W}{2}$;
        \item if $\xi \le \frac{W}{2}$, then $\xi \ge \rho(x,W) \iff x \le \sqrt{2W\xi}$.
    \end{itemize}
    Hence
    \begin{equation}
        \sum_{p=0}^{n-1} \big[G_{I, \lambda_{pK}}(\bx_{pK}) + A_{pK} \big] \le
        \begin{cases}
            2H_0 + 2B_n + \frac{W}{2} & \text{if } 2H_0 + 2B_n \ge
\frac{W}{2} \\
            2R\sqrt{nK(L_f + \lambda_0 n^q)\big(H_0 + B_n \big)} & \text{otherwise,}
        \end{cases}
    \end{equation}
    where $2W\xi = nK(L_f+\lambda_0 n^q)R^2\big(4H_0 + 4B_n \big)$ gives the second case. The condition $\xi \ge \frac{W}{2}$ is equivalent to $2\xi \ge W$, i.e. $n \le \frac{4H_0 + 4 B_n}{K(L_f+\lambda_0 n^q)R^2}$. Subtracting $\sum_{p=0}^{n-1}A_{pK}$ and dividing by $n$ yields
    \begin{equation}
    \label{e:bound-1}
    \frac1n \sum_{p=0}^{n-1}G_{I,\lambda_{pK}}(\bx_{pK}) \le 
    \begin{cases}
        \frac{2H_0 + 2B_n - \sum_{p=0}^{n-1}A_{pK}}{n} + \frac{K(L_f+\lambda_0 n^q)R^2}{2} & \text{if } n \le \frac{4H_0 + 4B_n}{K(L_f + \lambda_0 n^q)R^2}, \\
        2R \sqrt{\frac{K(L_f+\lambda_0 n^q)(H_0 + B_n )}{n}} - \frac{\sum_{p=0}^{n-1}A_{pK}}{n} & \text{otherwise.}
    \end{cases}
    \end{equation}
    Since $\sup_{\bx \in \CCX}\distD^2(\bx) \le R^2$, $B_n \le
    \frac{R^2}{2} (\lambda_n - \lambda_0) = \frac{\lambda_0 R^2}{2}\big({(n+1)}^q - 1\big)$. Thus, we reach the second case
of~\eqref{e:bound-1} once $n > \big(4H_0 + 2\lambda_0\big({(n+1)}^q - 1\big)R^2\big)/\big(K(L_f + \lambda_0 n^q R^2)\big)$, and since $q < \frac12$, the average Frank-Wolfe gap converges to zero. Defining $\overline{G}_n \coloneqq \max_{1\leq k\leq n}
\frac1k \sum_{p=0}^{k-1} G_{I,\lambda_{pK}}(\bx_{pK})$, we use
Lemma~\ref{l:bp-sum} (with $b_{p}$ in the lemma replaced by the
terms $b_{pK}$ here)
to find $B_n \le \frac{L_f^2\kappa^2}{\lambda_0} + q\overline G_n
(\ln(n)+1)$ for some $\kappa > 0$. We now set up to uniformly bound $\overline G_n$ with Lemma~\ref{l:tb1} for a superior rate.
    Using an AM-GM inequality on the second case of~\eqref{e:bound-1} with $c \in (0,1)$, we first find
    \begin{align}
    \label{e:amgm1first}
        \frac1n \sum_{p=0}^{n-1}G_{I,\lambda_{pK}}(\bx_{pK}) &\le 2\sqrt{ \frac{ KR^2(L_f+\lambda_0 n^q) \big(H_0+ B_n\big) }{n} } \\
        \label{amgm1second}
        &\le \frac{KR^2(L_f + \lambda_0 n^q)}{n^c} + \frac{H_0 +  B_n}{n^{1-c}}.
    \end{align}
    To balance, we require $q-c=c-1$, which yields $c=\frac{q+1}{2}$. Furthermore, using the bound on $B_n$ from~\eqref{e:bp-sum},
    \begin{equation}
    \label{e:amgm1}
        \frac1n \sum_{p=0}^{n-1}G_{I,\lambda_{pK}}(\bx_{pK}) \le
\frac{KR^2(L_f + \lambda_0) + H_0 +
\frac{L_f^2\kappa^2}{\lambda_0} + q \overline{G}_n (\ln(n)
+ 1) }{n^{(1-q)/2}}.
    \end{equation}
    Let
    \[
    y_n \coloneqq \frac1n\sum_{p=0}^{n-1}
G_{I,\lambda_{pK}}(\bx_{pK}), 
\quad
 r_n \coloneqq \frac{ KR^2(L_f+\lambda_0) +H_0
+\frac{L_f^2\kappa^2}{\lambda_0} }{n^{(1-q)/2}}, \quad C := q,
    \]
    so that $\overline G_n=\max_{1 \le k \le n}y_k$. Since $r_n \to 0$ and $(1-q)/2 > 0$, Lemma~\ref{l:tb2log} shows that there exists $M<+\infty$ such that $\overline G_n \le M$ for every $n\geq1$. Therefore, applying Lemma~\ref{l:bp-sum} with $\overline G_n \le M$ gives
    \begin{equation}
        B_n \le \frac{L_f^2\kappa^2}{\lambda_0} + qM(\ln(n) + 1).
    \label{e:bn-bound}
    \end{equation}
    Using an AM-GM inequality again on the second case of
\eqref{e:bound-1} and balancing with the same $c$,
    we rearrange~\eqref{e:amgm1first} to find 
    \begin{align}
        \frac1n \sum_{p=0}^{n-1}G_{I,\lambda_{pK}}(\bx_{pK}) &\le
\frac{ KR^2(L_f+\lambda_0 n^q)\sqrt{H_0 +  B_n} }{n^c} + \frac{
\sqrt{H_0 +  B_n} }{n^{1-c}} \notag \\
        &\le \frac{ \big( KR^2(L_f+ \lambda_0) + 1 \big) \sqrt{H_0 + \frac{L_f^2\kappa^2}{\lambda_0} + qM(\ln(n)+1)}}{n^{\frac{1-q}{2}}}.
    \end{align}
    Therefore, for $n \ge 1$,~\eqref{e:bound-1} yields an upper bound on $\frac1n\sum_{p=0}^{n-1}G_{I,\lambda_{pK}}(\bx_{pK})$ of
    \begin{equation}
        \begin{cases}
            \displaystyle \frac{ 2H_0 +
\frac{2L_f^2\kappa^2}{\lambda_0} + 2qM (\ln(n)+1) -\sum_{p=0}^{n-1}A_{pK} }{n} + \frac{K(L_f+\lambda_0 n^q)R^2}{2} & \displaystyle \text{if } n\le \frac{ 4(H_0+ \frac{L_f^2\kappa^2}{\lambda_0} + qM (\ln(n)+1)) }{ K(L_f+\lambda_0 n^q)R^2 },\\[1.5em]
            
            \displaystyle \frac{ \big( KR^2(L_f + \lambda_0) + 1
\big) \sqrt{H_0 + \frac{L_f^2\kappa^2}{\lambda_0} +
qM(\ln(n)+1)}}{n^{\frac{1-q}{2}}} -
\frac{\sum_{p=0}^{n-1}A_{pK}}{n} & \text{otherwise.}
        \end{cases}
    \end{equation}
    For each $n$, define $p_n \in \argmin_{\floor{n/2} \le p \le n-1}
    G_{I,\lambda_{pK}}(\bx_{pK})$. Since the smoothed Frank-Wolfe gaps are nonnegative, the same argument
    as~\cite[Corollary~5.5]{frames} shows that
$G_{I,\lambda_{p_nK}}(\bx_{p_nK}) \to 0$,
    only carrying an extra prefactor of $2$, at the same rate
as~\eqref{e:bound-3}.
    In particular, we bound $\distD(\bx_{p_nK})$ via
Lemma~\ref{l:tb1} and $G_{I,\lambda_{p_nK}}(\bx_{p_nK})$ via~\eqref{e:bound-3}.
    Using~\cite[Lemma~6.4]{frames} and the equality of the gaps
in~\eqref{e:oggap} shows~\eqref{e:big-o}.
    Consider an accumulation point $\bx^*$ of ${\{ \bx_{p_nK}
\}}_{n\in\NN}$, which is guaranteed to exist due to compactness of $\CCX$.
    We find from~\eqref{e:big-o} that $\distD(\bx^*) = 0$:
    therefore, by~\cite[Proposition~2.1]{scg}, $A\bx^* \in \CCN$.
    Moreover, since $\CCN$ is compact and $f$ is smooth, the Frank-Wolfe gap mapping of~\eqref{e:p},
    \[
    x \mapsto \max_{v \in \CCN} \scal{\nabla f(x)}{x-v},
    \]
    is continuous; since $A\bx^* \in \CCN$ (and thus the gaps are
    nonnegative), using~\eqref{e:big-o} and taking the limit yields
    \[
    \max_{v \in \CCN} \scal{\nabla f(A\bx^*)}{A\bx^* - v} = 0.
    \]
    Therefore, every accumulation
    point $\bx^*$ of ${\{ \bx_{p_nK} \}}_{n \in \NN}$ is a stationary point of~\eqref{e:ps-ref},
    and $A\bx^*$ is a stationary point of~\eqref{e:p}.
\end{proof}
In view of Remark~\ref{r:At}, recall that $A_t\geq 0$ corresponds to
partial Frank-Wolfe gaps for re-activated components. Since these
terms are subtracted in the convergence rate of
Theorem~\ref{thm:conv-fw-gaps}, this suggests that re-activating
components over the course of one epoch could improve the
convergence bound.

\begin{remark}[Optimal smoothing parameter exponent]
\label{r:q13}
\eqref{e:big-o} provides a rate on finding a stationary point of the
splitting problem~\eqref{e:ps-ref}, and thus the original problem~\eqref{e:p}.
In the result of Theorem~\ref{thm:conv-fw-gaps}, $q \in \left]0,\frac12\right[$
can be raised to prioritize feasibility, or lowered to prioritize
optimality. To balance feasibility and optimality, our analysis suggests $q=\frac13$
balances both rates, achieving a rate on the splitting problem of $\mathcal O \Big(\sqrt{\ln(n)}/n^{1/3} \Big)$. This improves upon the known $\mathcal O (1/n^{1/4})$ rate~\cite[Theorem~6.5]{frames}, and up to logarithmic factors, matches the unconstrained rate of~\cite{Bohm21}.
\end{remark}

{\bf Future Work.}
Next steps on this project involve numerical experiments as well as
incorporating backtracking linesearch for the step-sizes
$\gamma_t^i$, to allow for the setting when $L_f$ is unknown. Other
interesting directions involve
incorporation of stochastic estimation of gradients $\nabla f$ and
adaptive selection of the penalty schedule $\lambda_t$.

{\bf Acknowledgments.} NH and ZW were supported by NSF DMS-2532423.
We thank Arsenii Herasymov for early correspondence on this topic. 
We thank Aurora Gardner for reviewing an early draft of this
article.

\end{document}